\documentclass[11pt,a4paper]{article}
\usepackage[T1]{fontenc}
\usepackage{lmodern}
\usepackage{amsmath,amssymb,amsthm,mathtools,geometry,needspace}
\usepackage[hidelinks]{hyperref}
\allowdisplaybreaks[2]
\theoremstyle{plain}
\newtheorem{thm}{Theorem}
\newtheorem{lem}{Lemma}
\newtheorem{cor}{Corollary}
\newtheorem*{remark}{Remark}

\newcommand{\N}{\mathbb{Z}_{>0}}
\newcommand{\R}{\mathbb{R}}
\newcommand{\w}{\boldsymbol{w}}
\newcommand{\one}{\boldsymbol{1}}
\newcommand{\x}{\boldsymbol{x}}
\newcommand{\y}{\boldsymbol{y}}
\newcommand{\dd}{\,\mathrm{d}}
\newcommand{\pos}[1]{\left(#1\right)_+}
\hypersetup{pdftitle={Extremal Riesz Means and Stability for Lattice Points in Simplices},pdfauthor={Gangsong Leng, Yifan Lu, Rui Tong, Tongle Zhu}}
\begin{document}
\pagestyle{plain}
\begin{center}
{\LARGE\bfseries Extremal Riesz Means and Stability for\\[2pt] Lattice Points in Simplices\par}
\vspace{0.7em}
{\large Gangsong Leng$^{1}$\quad Yifan Lu$^{2}$\quad Rui Tong$^{3}$\quad Tongle Zhu$^{4}$\par}
\vspace{0.35em}
{\small $^1$ East China Normal University, Shanghai 200241, China\enspace (\href{mailto:lenggangsong@163.com}{\nolinkurl{lenggangsong@163.com}})\par
$^2$ Wenzhou Middle School, Zhejiang 325000, China\enspace (\href{mailto:luyifan314@gmail.com}{\nolinkurl{luyifan314@gmail.com}})\par $^3$ Shanghai Shumaisite Education Co., Ltd., Shanghai 200127, China\par $^4$ Hengshui High School, Hebei 053000, China\enspace (\href{mailto:2066389780@qq.com}{\nolinkurl{2066389780@qq.com}})\par}
\vspace{0.25em}
\end{center}
\noindent\textbf{Abstract.}\quad For positive weights $w_1,\ldots,w_d$ with $\prod_i w_i=1$, we prove that the first-order Riesz mean of positive integer lattice points is bounded above by the average of the equal-weight Riesz mean over the unit interval centered at the given threshold. The proof combines symmetric averaging of the positive-part function, monotonicity under scaling, and induction on the dimension. We determine all equality cases and obtain the exact maximum at half-integer thresholds. As an application, we minimize the product of coordinate sums over lattice sets of cardinality $\binom md$, identify the unique minimizer, and derive a lower bound and a two-term asymptotic expansion for arbitrary cardinalities. We also establish an exact local stability identity, a global quantitative stability bound at half-integer thresholds, and a quantitative stability inequality for the heat trace. Finally, a variational identity relates the two extremal problems, characterizes the intervals of thresholds at which equal weights are optimal, and determines when the maximizing weights are unique.


\section{Introduction}
Let $d$ be a positive integer and let $\w=(w_1,\ldots,w_d)$ be a vector of positive weights. For any real $t$, define the first-order Riesz mean by
\begin{equation}\label{def:R}
 R_{\w}(t)=\sum_{\x\in\N^d}(t-\w\cdot\x)_+,
 \qquad u_+=\max\{u,0\},\qquad
 \w\cdot\x=\sum_{i=1}^d w_i x_i.
\end{equation}
Since $w_i>0$, only finitely many terms in this sum are nonzero for each fixed $t$. The corresponding lattice-point counting function is
\begin{equation}\label{def:count}
 N_{\w}(t)=\#\{\x\in\N^d:\w\cdot\x\le t\}.
\end{equation}
Integrating term by term, we obtain, for $t\ge0$,
\begin{equation}\label{eq:integratecount}
 R_{\w}(t)=\int_0^t N_{\w}(s)\dd s.
\end{equation}
Thus the first-order Riesz mean is the integral of the counting function.

Throughout the paper we impose the normalization
\begin{equation}\label{eq:normal}
 w_i>0\quad(1\le i\le d),\qquad \prod_{i=1}^d w_i=1.
\end{equation}
For $t>0$, the right simplex $\{\x\in\R_{\ge0}^d:\w\cdot\x\le t\}$ has volume $t^d/d!$, independently of the weights satisfying \eqref{eq:normal}. We study the maxima of first-order Riesz means under this fixed-volume constraint and quantify the loss away from the maximizing weights. Throughout, $\one=(1,\ldots,1)$, with its dimension understood from the context.

Our central result is the following discrete comparison inequality.

\begin{thm}\label{thm:comparison}
Let $d\ge1$, $w_1,\ldots,w_d>0$, and $\prod_{i=1}^d w_i=1$. Then, for every real $t$,
\begin{equation}\label{eq:compare}
 R_{\w}(t)\le\int_{-1/2}^{1/2} R_{\one}(t+s)\dd s.
\end{equation}
If $t\le d-1/2$, both sides vanish. If $t>d-1/2$, equality holds if and only if $\w=\one$ and $t=m+1/2$ for some integer $m\ge d$.
\end{thm}

When $t=m+1/2$ with $m\ge d$ an integer, $R_{\one}$ is affine on $[m,m+1]$. Consequently, Theorem~\ref{thm:comparison} yields the exact extremum
\begin{equation}\label{eq:introexact}
 \max_{\substack{w_i>0\, (1\le i\le d)\\\prod_iw_i=1}} R_{\w}\left(m+\frac12\right)
 =\binom m{d+1}+\frac12\binom md,
\end{equation}
with equality only at $\w=\one$. We apply this extremal result to the minimization of the product of coordinate sums of finite sets of positive integer lattice points and obtain quantitative stability estimates for equal weights. For nonnegative integers $m,k$, we adopt the convention $\binom mk=0$ if $k>m$.

Counting positive integer lattice points in right simplices is a classical problem in number theory and discrete geometry. In 2006, Yau and Zhang~\cite{YZ} established a product-type upper bound for the number of positive integer lattice points when $d\ge3$ and applied it to singularity theory. In a 2026 preprint, Liu, Yau and Zuo~\cite{LYZ} proved Yau's number-theoretic conjecture. Their main theorem states the following: let $d\ge3$, $a_1\ge\cdots\ge a_d>1$, and put
\[
 P_d(a_1,\ldots,a_d)=\#\left\{\x\in\N^d:\sum_{i=1}^d\frac{x_i}{a_i}\le1\right\}.
\]
If $P_d(a_1,\ldots,a_d)>0$, then
\begin{equation}\label{eq:yau}
 d!P_d(a_1,\ldots,a_d)
 \le\prod_{i=1}^d(a_i-1)-(a_d-1)^d+\prod_{j=0}^{d-1}(a_d-j),
\end{equation}
with equality if and only if $a_1=\cdots=a_d=m$ for some integer $m\ge d$.

Inequality \eqref{eq:yau} is a sharp polynomial bound for the count at prescribed intercepts. Our problem, by contrast, concerns the maximization of a Riesz mean over shapes with a fixed product of intercepts. By adding one lattice coordinate and using linear interpolation, \cite{LYZ} also derives an upper bound for first-order Riesz means of harmonic oscillators when all frequency ratios are rational (Corollary 1.3) and establishes a phase-space integral bound valid for arbitrary positive frequencies (equation (2.9)). Our Theorem~\ref{thm:comparison} neither relies on polynomial counting bounds nor requires rational weight ratios. The comparison is with an average of the discrete equal-weight Riesz mean, rather than with a phase-space integral.

In the context of lattice-point optimization, Laugesen and Liu~\cite{LL} studied area-preserving coordinate stretching. Under the normalization of equal axis intercepts and the concavity, monotonicity, and regularity assumptions of their Theorems 3 and 4, they proved that the stretching factor maximizing the lattice-point count tends to $1$. The straight hypotenuse of a right triangle does not satisfy the strict negativity assumption on the second derivative. Marshall and Steinerberger~\cite{MS} subsequently showed that there is no unique limiting shape for right triangles maximizing the lattice-point count at fixed area. Turning to Riesz means, Larson~\cite{Larson}, Theorem 1.3, proved that the optimal stretching parameter for Riesz means of any positive order on the two-dimensional positive integer lattice tends to $1$; his theorem also allows more general shifts. In the first-order, unshifted case, we establish a finite-threshold comparison in arbitrary dimension and derive the exact extremum \eqref{eq:introexact}. Section 5 discusses the connection with spectral optimization for harmonic oscillators.

\section{Comparison inequalities for Riesz means}
To prove Theorem~\ref{thm:comparison}, we first introduce a symmetric integral average of the positive-part function. Define
\begin{equation}\label{eq:h}
 h(v)=\int_{-1/2}^{1/2}(v+s)_+\dd s
 =\frac12\left[(v+1/2)_+^2-(v-1/2)_+^2\right].
\end{equation}
This function is continuously differentiable and convex, with
\[
 h(v)=\begin{cases}
 0,&v\le-1/2,\\
 \tfrac12(v+1/2)^2,&-1/2\le v\le1/2,\\
 v,&v\ge1/2.
 \end{cases}
\]
Jensen's inequality gives $h(v)\ge v_+$, with equality if and only if $|v|\ge1/2$. On the other hand, direct differentiation yields
\begin{equation}\label{eq:hdil}
 vh'(v)-h(v)=\begin{cases}
 \frac12v^2-\frac18,&|v|\le1/2,\\
 0,&|v|>1/2.
 \end{cases}
\end{equation}
In particular, $vh'(v)\le h(v)$.

For a positive integer $k$, define
\begin{equation}\label{eq:H}
 H_k(t)=\sum_{s\ge k}\binom{s-1}{k-1}h(t-s).
\end{equation}
Since there are $\binom{s-1}{k-1}$ positive integer $k$-tuples with sum $s$, we have
\begin{align}
 H_k(t)&=\sum_{\x\in\N^k}h(t-x_1-\cdots-x_k)
 =\int_{-1/2}^{1/2}R_{\one}(t+s)\dd s,\label{eq:Hint}\\
 H_{k+1}(t)&=\sum_{j\ge1}H_k(t-j).\label{eq:Hrec}
\end{align}
Here the dimension of $\one$ is determined by the corresponding Riesz mean. The function $H_k$ is continuously differentiable, and
\[
 H_k(t)>0\quad\Longleftrightarrow\quad H_k'(t)>0
 \quad\Longleftrightarrow\quad t>k-1/2.
\]
The following two lemmas are the key to the induction argument.

\Needspace{3\baselineskip}
\begin{lem}\label{lem:scale}
Let $L$ be real and define
\[
 \Phi_L(r)=r\sum_{\ell\ge0}(L-r\ell)_+,\qquad r>0.
\]
If $L\le0$, then $\Phi_L(r)\equiv0$; if $L>0$, then $\Phi_L$ is strictly increasing on $(0,+\infty)$.
\end{lem}
\begin{proof}
It suffices to consider $L>0$. On an open interval where exactly $n$ terms are positive,
\[
 \Phi_L(r)=nrL-\frac{n(n-1)}2r^2,
 \qquad \Phi_L'(r)=n\bigl[L-(n-1)r\bigr]>0.
\]
On any compact subinterval of $(0,+\infty)$, the number of positive terms changes only finitely many times, and $\Phi_L$ is continuous. Hence $\Phi_L$ is strictly increasing throughout $(0,+\infty)$.
\end{proof}

\begin{lem}\label{lem:H}
For every positive integer $k$, real $t$, and real $r\ge1$, we have
\begin{align}
 tH_k'(t)-H_k(t)&\le k\sum_{\ell\ge0}H_k'(t-\ell),\label{eq:Hfirst}\\
 \sum_{\ell\ge0}H_k'(t-\ell)&\le r\sum_{\ell\ge0}H_k'(t-r\ell).\label{eq:Hsecond}
\end{align}
If $r>1$ and $H_k'(t)>0$, inequality \eqref{eq:Hsecond} is strict.
\end{lem}
\begin{proof}
By \eqref{eq:hdil},
\[
 th'(t-s)-h(t-s)\le s h'(t-s).
\]
Using $s\binom{s-1}{k-1}=k\binom{s}{k}$, we obtain
\[
 tH_k'(t)-H_k(t)\le k\sum_{s\ge k}\binom{s}{k}h'(t-s).
\]
On the other hand, the combinatorial identity $\sum_{j=k}^{s}\binom{j-1}{k-1}=\binom{s}{k}$ gives
\[
 \sum_{\ell\ge0}H_k'(t-\ell)=\sum_{s\ge k}\binom{s}{k}h'(t-s).
\]
This proves \eqref{eq:Hfirst}.

Since $h'(v)=(v+1/2)_+-(v-1/2)_+$, differentiating \eqref{eq:H} and collecting terms gives
\begin{equation}\label{eq:ramp}
 H_k'(t)=\sum_{s\ge k}c_{k,s}(t-s+1/2)_+,
 \quad c_{k,s}=\binom{s-1}{k-1}-\binom{s-2}{k-1}\ge0,
\end{equation}
where the second binomial coefficient is taken to be zero when $s=k$. By Pascal's identity, $c_{k,s}=\binom{s-2}{k-2}$ for $k\ge2$ and $s>k$, while $c_{1,s}=0$ for $s>1$. Thus all coefficients are nonnegative, and $c_{k,k}=1$.

For each $s$, take $L=t-s+1/2$ in Lemma~\ref{lem:scale} and compare $\Phi_L(1)$ with $\Phi_L(r)$. This yields
\[
 \sum_{\ell\ge0}(t-s+1/2-\ell)_+
 \le r\sum_{\ell\ge0}(t-s+1/2-r\ell)_+.
\]
Multiplying by $c_{k,s}$ and summing proves \eqref{eq:Hsecond}. If $H_k'(t)>0$, at least one positive coefficient corresponds to $L>0$. For $r>1$, the strict monotonicity in Lemma~\ref{lem:scale} then makes \eqref{eq:Hsecond} strict.
\end{proof}

\begin{proof}[Proof of Theorem~\ref{thm:comparison}]
We prove $R_{\w}(t)\le H_d(t)$ by induction on $d$. When $d=1$, the normalization gives $w_1=1$. Summing $v_+\le h(v)$ term by term yields $R_{\one}(t)\le H_1(t)$.

Assume that the result holds for $d=k$. For $d=k+1$, we may suppose that
\[
 b=w_{k+1}=\max_{1\le i\le k+1}w_i\ge1,
 \qquad a=b^{-1/k}.
\]
The geometric mean of the remaining $k$ weights is $a$, so the product of $w_i/a$ ($1\le i\le k$) is one. Fixing the last coordinate $j$, the induction hypothesis and homogeneity of the positive-part function give
\begin{align*}
 R_{\w}(t)&=a\sum_{j\ge1}\sum_{\x\in\N^k}
 \left(\frac{t-bj}{a}-\sum_{i=1}^k\frac{w_i}{a}x_i\right)_+\\
 &\le a\sum_{j\ge1}H_k\left(\frac{t-bj}{a}\right).
\end{align*}
To compare the right-hand side with $H_{k+1}(t)$, fix $t$, regard $b\ge1$ as a variable, and set
\begin{equation}\label{eq:G}
 G(b)=a\sum_{j\ge1}H_k(y_j),\qquad a=b^{-1/k},\qquad y_j=\frac{t-bj}{a}.
\end{equation}
Only finitely many summands can be nonzero on each compact interval of $b$, so termwise differentiation is justified. Noting that $a'=-a/(kb)$ and $y_j'=y_j/(kb)-j/a$, we obtain
\begin{equation}\label{eq:Gdiff}
 \frac{kb}{a}G'(b)=\sum_{j\ge1}\bigl[y_jH_k'(y_j)-H_k(y_j)\bigr]
 -\frac{kb}{a}\sum_{j\ge1}jH_k'(y_j).
\end{equation}
Since $b/a\ge1$, Lemma~\ref{lem:H} yields
\begin{align*}
 &\sum_{j\ge1}\bigl[y_jH_k'(y_j)-H_k(y_j)\bigr]\\
 &\quad\le k\sum_{j\ge1}\sum_{\ell\ge0}H_k'(y_j-\ell)\\
 &\quad\le\frac{kb}{a}\sum_{j\ge1}\sum_{\ell\ge0}H_k'\left(\frac{t-b(j+\ell)}a\right)\\
 &\quad=\frac{kb}{a}\sum_{n\ge1}nH_k'\left(\frac{t-bn}a\right).
\end{align*}
The last equality follows by counting the $n$ pairs $(j,\ell)$ with $j\ge1$, $\ell\ge0$ and $j+\ell=n$. Substitution into \eqref{eq:Gdiff} gives $G'(b)\le0$. Hence, by the recurrence \eqref{eq:Hrec},
\[
 R_{\w}(t)\le G(b)\le G(1)=\sum_{j\ge1}H_k(t-j)=H_{k+1}(t).
\]
The induction is complete. Combining this with \eqref{eq:Hint} proves \eqref{eq:compare}.

We now determine the equality cases. If $t\le d-1/2$, then $H_d(t)=0$, so both sides vanish. Suppose $t>d-1/2$ and $\w\ne\one$. Then $b>1$ and $G(1)=H_d(t)>0$. If $G(b)=0$, clearly $R_{\w}(t)<H_d(t)$. If $G(b)>0$, monotonicity of $G$ implies $G(c)>0$ for every $1<c<b$. For each such $c$, at least one $H_k'((t-cj)c^{1/k})$ is positive. The strictness statement in Lemma~\ref{lem:H} gives $G'(c)<0$, and hence $G(b)<G(1)$. Thus equality requires $\w=\one$. For equal weights, \eqref{eq:h} shows that $h(v)=v_+$ if and only if $|v|\ge1/2$. Since the multiplicities $\binom{s-1}{d-1}$ are positive, equality holds precisely when no integer $s\ge d$ satisfies $|t-s|<1/2$. Under the condition $t>d-1/2$, this is equivalent to $t=m+1/2$ for an integer $m\ge d$.
\end{proof}

\begin{remark}
The difference between the averaged and unaveraged equal-weight Riesz means has a simple explicit form. Indeed, \eqref{eq:h} gives $h(v)-v_+=\tfrac12(1/2-|v|)_+^2$. Hence, if $s\ge d$ is an integer and $|t-s|\le1/2$, then
\[
 H_d(t)-R_{\one}(t)=\frac12\binom{s-1}{d-1}(1/2-|t-s|)^2.
\]
For $t\le d-1/2$, the difference is zero. Between any two consecutive half-integers, at most one integer $s\ge d$ contributes a nonzero term to this difference. In particular, the difference vanishes at half-integer thresholds.

Inequality \eqref{eq:compare} is not a pointwise comparison with the equal-weight Riesz mean itself. For example, take $d=2$, $\w=(4/5,5/4)$, and $t=3$. Then
\[
 R_{\w}(3)=\frac{19}{20}+\frac3{20}=\frac{11}{10}>1=R_{\one}(3).
\]
Thus one cannot in general replace the right-hand side of \eqref{eq:compare} by $R_{\one}(t)$. Averaging the positive-part function over an interval of unit length both permits the use of scaling monotonicity and preserves exactness at half-integer thresholds.
\end{remark}

We next give a continuous comparison inequality complementary to Theorem~\ref{thm:comparison}. After shifting the threshold and normalizing the frequencies, the inequality is equation (2.9) of \cite{LYZ}. For completeness, we reproduce the unit-cube integration argument and establish all equality cases.
\begin{thm}\label{thm:continuous}
Let $d\ge1$, $w_1,\ldots,w_d>0$, and $\prod_{i=1}^d w_i=1$. Then, for every real $t$,
\begin{equation}\label{eq:continuous}
 R_{\w}(t)\le\frac{1}{(d+1)!}
 \pos{t-\frac12\sum_{i=1}^d w_i}^{d+1}.
\end{equation}
If $d\ge2$, equality holds if and only if $t\le\frac12\sum_i w_i$. If $d=1$, equality holds if and only if $t\le1/2$ or $t=m+1/2$ for a positive integer $m$.
\end{thm}
\begin{proof}
For every positive integer lattice point $\x=(x_1,\ldots,x_d)$, consider the unit cube centered at $\x$:
\[
 Q_{\x}=\prod_{i=1}^d[x_i-1/2,x_i+1/2].
\]
The function $\y\mapsto(t-\w\cdot\y)_+$ is convex. Since the cube has volume one, Jensen's inequality gives
\[
 (t-\w\cdot\x)_+\le\int_{Q_{\x}}(t-\w\cdot\y)_+\dd\y.
\]
These cubes have pairwise disjoint interiors and their union is $[1/2,+\infty)^d$. Summing over all positive integer lattice points, changing variables by $z_i=w_i(y_i-1/2)$, and using $\prod_iw_i=1$, we obtain
\[
 R_{\w}(t)\le\int_{\R_{\ge0}^d}\left(t-\frac12\sum_{i=1}^d w_i-\sum_{i=1}^d z_i\right)_+\dd\boldsymbol{z}.
\]
Put $T=t-\frac12\sum_i w_i$. For $T\le0$, the integral vanishes. For $T>0$, the simplex volume formula gives
\begin{align*}
 \int_{\R_{\ge0}^d}(T-\textstyle\sum_i z_i)_+\dd\boldsymbol{z}
 &=\int_0^T\operatorname{Vol}\{\boldsymbol{z}\ge0:\textstyle\sum_i z_i\le s\}\dd s\\
 &=\int_0^T\frac{s^d}{d!}\dd s=\frac{T^{d+1}}{(d+1)!}.
\end{align*}
This proves \eqref{eq:continuous}.

We now examine equality. If $T\le0$, both sides vanish. Suppose $T>0$ and $d\ge2$. The hyperplane $\w\cdot\y=t$ intersects the open region $(1/2,+\infty)^d$. A point of this intersection can be chosen off every cube boundary: for example, make a sufficiently small displacement along the direction
\[
 (1,\ldots,1,-(w_1+\cdots+w_{d-1})/w_d)
\]
within the intersection. Since every component of this direction is nonzero, one can ensure that none of the coordinates is a half-integer. The interior of the cube containing the chosen point has positive volume on both sides of the hyperplane, so $t-\w\cdot\y$ takes both positive and negative values on that cube. Jensen's inequality is therefore strict on this cube. Hence \eqref{eq:continuous} is strict. If $d=1$, then $w_1=1$; for $t>1/2$, equality in Jensen's inequality on every unit interval holds precisely when $t$ is a common endpoint of two adjacent intervals, that is, when $t$ is a half-integer.
\end{proof}

By the arithmetic--geometric mean inequality, $\sum_i w_i\ge d$. Thus Theorem~\ref{thm:continuous} also gives the weight-independent bound $(t-d/2)_+^{d+1}/(d+1)!$. This continuous bound, however, does not generally retain exactness at half-integer thresholds.

\section{Exact extrema and product inequalities}
\begin{thm}\label{thm:exact}
Let $m\ge d\ge1$ be integers, $w_1,\ldots,w_d>0$, and $\prod_{i=1}^d w_i=1$. Then
\begin{equation}\label{eq:exact}
 R_{\w}\left(m+\frac12\right)\le\binom m{d+1}+\frac12\binom md.
\end{equation}
Equality holds if and only if $w_1=\cdots=w_d=1$.
\end{thm}
\begin{proof}
Set $t=m+1/2$. Since $R_{\one}$ is affine on $[m,m+1]$, Theorem~\ref{thm:comparison} gives $R_{\w}(t)\le\int_m^{m+1}R_{\one}(s)\dd s=R_{\one}(t)$, with equality if and only if $\w=\one$.

By the stars-and-bars formula, there are $\binom{s-1}{d-1}$ positive integer $d$-tuples of sum $s$ and $\binom md$ such tuples of sum at most $m$. Hence
\begin{align*}
 R_{\one}(m+\tfrac12)
 &=\sum_{s=d}^{m}(m+\tfrac12-s)\binom{s-1}{d-1}\\
 &=\sum_{j=d}^{m-1}\binom jd+\frac12\binom md
 =\binom m{d+1}+\frac12\binom md.
\end{align*}
\end{proof}

We now apply the Riesz mean inequality to the minimization of a product associated with a lattice set. For a nonempty finite set $A\subset\N^d$, write
\begin{equation}\label{eq:S}
 N=|A|,\qquad S_i=\sum_{\x\in A}x_i\quad(1\le i\le d),\qquad
 G_A=\left(\prod_{i=1}^dS_i\right)^{1/d}.
\end{equation}
Note that $S_i>0$. Taking $w_i=G_A/S_i$, we have $\prod_iw_i=1$ and
\begin{equation}\label{eq:duality}
 Nt-dG_A=\sum_{\x\in A}(t-\w\cdot\x)
 \le R_{\w}(t),\qquad t\in\R.
\end{equation}
This relation connects the weight optimization problem with the minimization of products of coordinate sums. In dimension two, the sharp leading constant $2/9$ in the product inequality was established in K\"{o}MaL Problem A.852~\cite{Komal}. We obtain exact minima at binomial cardinalities and sharper bounds in arbitrary dimension.

\begin{thm}\label{thm:productexact}
Let $m\ge d\ge1$ be integers, let $A\subset\N^d$ with $|A|=\binom md$, and put $S_i=\sum_{\x\in A}x_i$. Then
\begin{equation}\label{eq:productexact}
 \prod_{i=1}^d S_i\ge\binom{m+1}{d+1}^{\!d}.
\end{equation}
Equality holds if and only if
\begin{equation}\label{eq:Aexact}
 A=A_m:=\{\x\in\N^d:x_1+\cdots+x_d\le m\}.
\end{equation}
\end{thm}
\begin{proof}
Choose the weights as in \eqref{eq:duality}. Taking $t=m+1/2$, Theorem~\ref{thm:exact} yields
\begin{align*}
 \left(m+\tfrac12\right)\binom md-dG_A
 &\le R_{\w}\left(m+\tfrac12\right)\\
 &\le\binom m{d+1}+\frac12\binom md\\
 &=\left(m+\tfrac12\right)\binom md-d\binom{m+1}{d+1}.
\end{align*}
Rearranging gives $G_A\ge\binom{m+1}{d+1}$, which proves \eqref{eq:productexact}.

If equality holds, the equality condition of Theorem~\ref{thm:exact} implies $w_1=\cdots=w_d=1$. Equality in \eqref{eq:duality} further requires that $A$ contain every positive integer lattice point with $\sum_i x_i<t$ and no point with $\sum_i x_i>t$. As $t=m+1/2$ is not an integer, this forces $A=A_m$.

Conversely, $A_m$ contains exactly $\binom md$ points. By symmetry and the identity
\begin{align*}
 \sum_{\x\in A_m}\sum_{i=1}^d x_i
 &=\sum_{s=d}^{m}s\binom{s-1}{d-1}\\
 &=d\sum_{s=d}^{m}\binom{s}{d}=d\binom{m+1}{d+1},
\end{align*}
every coordinate sum equals $\binom{m+1}{d+1}$, so equality holds.
\end{proof}

We next allow arbitrary cardinalities, not necessarily binomial coefficients.

\begin{thm}\label{thm:product}
Let $d\ge1$, $A\subset\N^d$, $|A|=N\ge1$, and $S_i=\sum_{\x\in A}x_i$. Then
\begin{equation}\label{eq:product}
 \prod_{i=1}^d S_i\ge N^d\left(\frac{(d!N)^{1/d}}{d+1}+\frac12\right)^d.
\end{equation}
The inequality is strict for $d\ge2$. For $d=1$, equality holds if and only if $A=\{1,\ldots,N\}$.
\end{thm}
\begin{proof}
Choose the weights as in \eqref{eq:duality}, set $\rho=(d!N)^{1/d}$, and take $t=\frac12\sum_i w_i+\rho$. By Theorem~\ref{thm:continuous},
\[
 Nt-dG_A\le R_{\w}(t)\le\frac{\rho^{d+1}}{(d+1)!}=\frac{N\rho}{d+1}.
\]
Rearranging yields
\begin{equation}\label{eq:productweight}
 G_A\ge N\left(\frac{\rho}{d+1}+\frac1{2d}\sum_{i=1}^d w_i\right).
\end{equation}
Using $\sum_iw_i\ge d$ proves \eqref{eq:product}. Since $\rho>0$, the strictness in Theorem~\ref{thm:continuous} ensures that the inequality is strict for $d\ge2$. When $d=1$, the result reduces to the fact that the sum of $N$ distinct positive integers is at least $N(N+1)/2$, with equality precisely when the integers are $1,\ldots,N$.
\end{proof}

For positive integers $d,N$, let $M_d(N)$ denote the minimum product of the coordinate sums over all $N$-element sets of positive integer lattice points. This minimum exists, since the products are positive integers and the feasible family is nonempty. We now prove a two-term asymptotic formula.
\begin{thm}\label{thm:asymp}
Let $d\ge1$ be fixed. As $N\to\infty$,
\begin{equation}\label{eq:asymp}
 M_d(N)=\frac{d!}{(d+1)^d}N^{d+1}
 +\frac{d(d!)^{(d-1)/d}}{2(d+1)^{d-1}}N^{d+1-1/d}
 +O_d(N^{d+1-2/d}).
\end{equation}
The implied constant depends only on $d$.
\end{thm}
\begin{proof}
We may assume $d\ge2$, since $M_1(N)=N(N+1)/2$. Put $N_m=\binom md$ and $A_m=\{\x\in\N^d:\sum_i x_i\le m\}$. The computation in the proof of Theorem~\ref{thm:productexact} shows that every coordinate sum is $T_m=\binom{m+1}{d+1}=N_m(m+1)/(d+1)$. For fixed $d$, as $m\to\infty$,
\[
 (d!N_m)^{1/d}=\left(\prod_{j=0}^{d-1}(m-j)\right)^{1/d}
 =m-\frac{d-1}{2}+O_d(m^{-1}).
\]
Consequently, defining $f(N)=N[(d!N)^{1/d}/(d+1)+1/2]$, we have
\[
 T_m=f(N_m)+O_d(N_m^{1-1/d}).
\]
For general $N$, choose $m$ with $N_m\le N<N_{m+1}$, and adjoin any $N-N_m$ points of $A_{m+1}\setminus A_m$ to $A_m$. Denote the coordinate sums of the resulting set by $S_1,\ldots,S_d$. Since every added point has coordinate sum $m+1$,
\[
 \frac1d\sum_{i=1}^d S_i=T_m+\frac{m+1}{d}(N-N_m).
\]
By Pascal's identity,
\[
 T_{m+1}-T_m=\binom{m+1}{d}
 =\frac{m+1}{d}\binom m{d-1}
 =\frac{m+1}{d}(N_{m+1}-N_m).
\]
Thus the average of the coordinate sums is exactly the linear interpolant of $T_m$ and $T_{m+1}$ as a function of $N$. On the other hand, $N_m\le N<N_{m+1}$ and $N_{m+1}/N_m=(m+1)/(m+1-d)$ imply $N_m\asymp_d N$, and therefore
\[
 N_{m+1}-N_m=\binom m{d-1}=O_d(N^{1-1/d}).
\]
The notation $\asymp_d$ indicates upper and lower bounds for the ratio by positive constants depending only on $d$. Since $x\asymp_d N$ throughout the interpolation interval, $f''(x)=O_d(N^{1/d-1})$ uniformly. The standard remainder estimate for linear interpolation gives the following bound for the interpolation error:
\[
 \frac{(N_{m+1}-N_m)^2}{8}\max_{N_m\le x\le N_{m+1}}|f''(x)|
 =O_d(N^{1-1/d}).
\]
Combining this with the estimates for $T_m,T_{m+1}$ at the two endpoints, we obtain
\[
 \frac1d\sum_iS_i=f(N)+O_d(N^{1-1/d}).
\]
By the arithmetic--geometric mean inequality, $M_d(N)\le\prod_i S_i\le(\frac1d\sum_i S_i)^d$. Since $f(N)=O_d(N^{1+1/d})$, the lower bound in Theorem~\ref{thm:product} yields
\[
 f(N)^d\le M_d(N)\le f(N)^d+O_d(N^{d+1-2/d}).
\]
Expanding $f(N)^d$ proves \eqref{eq:asymp}.

\end{proof}

Theorems~\ref{thm:product} and \ref{thm:asymp} show that $d!/(d+1)^d$ is the best constant $c$ such that $\prod_iS_i\ge c N^{d+1}$ holds for every $N$ and every $N$-element set of positive integer lattice points.

\section{Stability of the extrema}
Theorem~\ref{thm:exact} determines the unique maximizing weights at half-integer thresholds. To quantify the loss due to deviations from equal weights, under the normalization \eqref{eq:normal} define
\begin{equation}\label{eq:Delta}
 \Delta(\w)=\sum_{i=1}^d(w_i-1-\log w_i)=\sum_{i=1}^d w_i-d.
\end{equation}
Since $x-1-\log x\ge0$ for all $x>0$, with equality only at $x=1$, we have $\Delta(\w)\ge0$, with equality if and only if $\w=\one$. Theorem~\ref{thm:continuous} can be rewritten as
\begin{equation}\label{eq:DeltaCont}
 R_{\w}(t)\le\frac{(t-d/2-\Delta(\w)/2)_+^{d+1}}{(d+1)!}.
\end{equation}
We first determine the loss of the Riesz mean in a neighborhood of the equal-weight vector.

\begin{thm}\label{thm:local}
Let $m\ge d\ge1$ be integers, $w_1,\ldots,w_d>0$, and $\prod_iw_i=1$. If
\begin{equation}\label{eq:localcond}
 \max_{1\le i\le d}|w_i-1|\le\frac1{2(m+1)},
\end{equation}
then the following exact identity holds:
\begin{equation}\label{eq:local}
 R_{\one}\left(m+\frac12\right)-R_{\w}\left(m+\frac12\right)
 =\binom{m+1}{d+1}\Delta(\w).
\end{equation}
\end{thm}
\begin{proof}
Put $\varepsilon=\max_i|w_i-1|$ and $t=m+1/2$. If $\sum_i x_i\le m$, then
\[
 \w\cdot\x\le(1+\varepsilon)m<m+\frac12.
\]
If $\sum_i x_i\ge m+1$, then
\[
 \w\cdot\x\ge(1-\varepsilon)(m+1)\ge m+\frac12.
\]
Thus, for both Riesz means, the strictly positive summands are indexed by $A_m$; points on the threshold contribute zero. By the coordinate-sum formula in the proof of Theorem~\ref{thm:productexact},
\begin{align*}
 R_{\one}(t)-R_{\w}(t)
 &=\sum_{\x\in A_m}\sum_{i=1}^d(w_i-1)x_i\\
 &=\binom{m+1}{d+1}\sum_{i=1}^d(w_i-1)
 =\binom{m+1}{d+1}\Delta(\w).
\end{align*}
\end{proof}

Write $w_i=e^{u_i}$, so that $\sum_i u_i=0$. As $\boldsymbol{u}\to\boldsymbol{0}$, Taylor expansion gives
\[
 \Delta(\w)=\sum_i(e^{u_i}-1-u_i)=\frac12\sum_i u_i^2+O\left(\sum_i|u_i|^3\right).
\]
Therefore, by Theorem~\ref{thm:local}, for fixed $m,d$,
\begin{align}
 &R_{\one}\left(m+\tfrac12\right)-R_{\w}\left(m+\tfrac12\right)\notag\\
 &\quad=\frac12\binom{m+1}{d+1}\sum_i u_i^2
 +O\left(\binom{m+1}{d+1}\sum_i|u_i|^3\right).\label{eq:localexp}
\end{align}
This formula determines the exact coefficient of the quadratic term in the extremal loss in logarithmic coordinates. A nonasymptotic local estimate is also available: if additionally $\max_i|u_i|\le\eta$, the integral remainder in Taylor's formula gives
\[
 \frac{e^{-\eta}}2\sum_i u_i^2\le\Delta(\w)\le\frac{e^{\eta}}2\sum_i u_i^2.
\]
Together with \eqref{eq:local}, this gives two-sided quadratic bounds for the local loss.

We next use the scaling monotonicity in the proof of Theorem~\ref{thm:comparison} to extend local stability to global quantitative stability.

\begin{cor}\label{cor:global}
Let $m\ge d\ge2$ be integers, $w_1,\ldots,w_d>0$, and $\prod_iw_i=1$. Put $b=\max_i w_i$. Then
\begin{equation}\label{eq:global}
 R_{\one}\left(m+\frac12\right)-R_{\w}\left(m+\frac12\right)
 \ge\frac3{16}\min\left\{(b-1)^2,\frac1{9(m-d+1)^2}\right\}.
\end{equation}
\end{cor}
\begin{proof}
Let $t=m+1/2$, $k=d-1$, and $J=m-d+1$, and retain the definition \eqref{eq:G} of $G$ from the proof of Theorem~\ref{thm:comparison}. By that proof and equality at half-integer thresholds for equal weights,
\[
 R_{\one}(t)-R_{\w}(t)\ge G(1)-G(b).
\]
For $c\ge1$, let $r=c^{1+1/k}$ and $L=(t-cJ)c^{1/k}-k+1/2$. Retaining the difference arising from \eqref{eq:Hsecond} in the estimate of \eqref{eq:Gdiff}, and using \eqref{eq:ramp}, we obtain
\begin{equation}\label{eq:globalderivative}
 -G'(c)\ge\frac{\Phi_L(r)-\Phi_L(1)}r.
\end{equation}
Indeed, with $L_{j,s}=(t-cj)c^{1/k}-s+1/2$, Lemma~\ref{lem:scale} shows that all differences $c_{k,s}[\Phi_{L_{j,s}}(r)-\Phi_{L_{j,s}}(1)]$ are nonnegative. It suffices to retain the single term $j=J$, $s=k$, noting that $c_{k,k}=1$.

For $1\le c\le1+1/(3J)$, put $v=c-1$, so $0\le v\le1/(3J)$. Since $c^{1/k}-1\le v/k$,
\[
 L=(k+1/2-Jv)c^{1/k}-k+1/2\ge1-Jv\ge\frac23.
\]
On the other hand,
\begin{align*}
 r-L&=(J+1)v c^{1/k}-(k-1/2)(c^{1/k}-1)\\
 &\ge\left(J+\frac1{2k}\right)v\ge v.
\end{align*}
Thus $2/3\le L\le r\le(4/3)^2=16/9$ and $r-L\ge v$. From the definition of $\Phi$ in Lemma~\ref{lem:scale},
\[
 \Phi_L(r)=rL,\qquad \Phi_L(1)=L+(L-1)_+.
\]
If $L\le1$, the difference is $(r-1)L\ge 2v/3$. If $L>1$, the difference is $(r-1)(L-1)+(r-L)\ge v$. Hence, by \eqref{eq:globalderivative},
\[
 -G'(c)\ge\frac{2v}{3r}\ge\frac38(c-1).
\]
Integrating from $1$ to $\min\{b,1+1/(3J)\}$ and using monotonicity of $G$ on $[1,+\infty)$ proves \eqref{eq:global}.
\end{proof}

Corollary~\ref{cor:global} gives an explicit stability bound on the entire normalized weight space. In particular, for fixed $d,m$, if a sequence of normalized weights satisfies $R_{\w}(m+1/2)\to R_{\one}(m+1/2)$, then \eqref{eq:global} implies $b\to1$. Since $b^{-(d-1)}\le w_i\le b$, the sequence of weight vectors converges to $\one$.

We now consider another function associated with the same lattice energy system. For $\lambda>0$, define the heat trace by
\begin{equation}\label{eq:Z}
 Z_{\w}(\lambda)=\sum_{\x\in\N^d}e^{-\lambda\w\cdot\x}
 =\prod_{i=1}^d\frac1{e^{\lambda w_i}-1}.
\end{equation}
The last equality follows from summing geometric series.

\begin{thm}\label{thm:heat}
Let $d\ge1$, $w_1,\ldots,w_d>0$, and $\prod_iw_i=1$, and put $\Delta(\w)=\sum_iw_i-d$. Then, for every $\lambda>0$,
\begin{equation}\label{eq:heat}
 Z_{\w}(\lambda)\le Z_{\one}(\lambda)
 \exp\left[-\left(\frac{\lambda}{1-e^{-\lambda}}-1\right)\Delta(\w)\right].
\end{equation}
Equality holds if and only if $\w=\one$.
\end{thm}
\begin{proof}
Define $f(x)=\log((e^x-1)/x)$ for $x>0$. Direct differentiation gives
\[
 f'(x)=\frac1{1-e^{-x}}-\frac1x,\qquad
 f''(x)=\frac1{x^2}-\frac{e^x}{(e^x-1)^2}>0.
\]
The last strict inequality follows from $e^{x/2}-e^{-x/2}>x$, since the derivative of the difference between the left-hand side and $x$ is $(e^{x/2}+e^{-x/2})/2-1>0$. Thus $f$ is strictly convex, and the tangent-line inequality gives
\[
 f(\lambda w_i)\ge f(\lambda)+\lambda f'(\lambda)(w_i-1),
\]
with equality if and only if $w_i=1$. As $\sum_i\log w_i=0$, equation \eqref{eq:Z} yields
\begin{align*}
 \log\frac{Z_{\one}(\lambda)}{Z_{\w}(\lambda)}
 &=\sum_i\bigl[f(\lambda w_i)-f(\lambda)\bigr]\\
 &\ge\lambda f'(\lambda)\sum_i(w_i-1).
\end{align*}
Substituting the expression for $f'(\lambda)$ and exponentiating proves \eqref{eq:heat} and its equality condition.
\end{proof}

Since $1-e^{-\lambda}<\lambda$, the coefficient $A(\lambda)=\lambda/(1-e^{-\lambda})-1$ is strictly positive. Theorem~\ref{thm:heat} gives the unique maximizer of the heat trace and quantifies the loss in terms of $\Delta(\w)$.

The Laplace transform relation between heat traces and Riesz means is well known; see equation (9) and Section 5 of \cite{Larson}. For completeness, we derive it for first-order Riesz means. For any $E>0$, direct integration gives
\[
 \int_0^{\infty}e^{-\lambda t}(t-E)_+\dd t=\frac{e^{-\lambda E}}{\lambda^2}.
\]
Substitute $E=\w\cdot\x$ and sum over all lattice points. Tonelli's theorem permits the interchange of summation and integration, giving
\begin{equation}\label{eq:Laplace}
 \int_0^{\infty}e^{-\lambda t}R_{\w}(t)\dd t=\frac{Z_{\w}(\lambda)}{\lambda^2}.
\end{equation}
Thus Theorem~\ref{thm:heat} equivalently yields
\begin{align}
 &\int_0^{\infty}e^{-\lambda t}\bigl[R_{\one}(t)-R_{\w}(t)\bigr]\dd t\notag\\
 &\quad\ge\frac{1-e^{-A(\lambda)\Delta(\w)}}{\lambda^2(e^{\lambda}-1)^d}.\label{eq:Laplacegap}
\end{align}
This is an integrated stability estimate; it does not assert pointwise optimality of equal weights at every threshold. The counterexample following Theorem~\ref{thm:comparison} demonstrates why the two notions must be distinguished.

\section{Lattice-point counts and spectral extrema}
\noindent\textbf{(1) Lattice-point counts and Riesz means.}
For $t>0$, the function $N_{\w}(t)$ counts positive integer lattice points in the right simplex with intercepts $t/w_1,\ldots,t/w_d$. When $d\ge3$ and the count is nonzero, all intercepts exceed one, and \eqref{eq:yau} applies after rearranging the intercepts. However, the extrema of the count and of the first-order Riesz mean need not coincide. For example, taking $d=3$, $t=9/2$, and $\w=(2/3,6/5,5/4)$, direct summation gives
\[
 \begin{aligned}
 N_{\w}(9/2)&=5>4=N_{\one}(9/2),\\
 R_{\w}(9/2)&=\frac{37}{15}<3=R_{\one}(9/2).
 \end{aligned}
\]
Thus, among simplices of fixed volume, a simplex containing more lattice points need not have a larger first-order Riesz mean.

Next take $d=3$, $\w=\one$, and $t=7/2$. Inequality \eqref{eq:yau} gives $N_{\one}(s)\le s(s-1)(s-2)/6$ for $3\le s\le7/2$, so direct integration yields
\[
 R_{\one}(7/2)\le\int_3^{7/2}\frac{s(s-1)(s-2)}6\dd s=\frac{99}{128},
\]
whereas Theorem~\ref{thm:exact} gives the exact value $1/2$. Hence directly integrating a polynomial counting bound need not preserve exactness at equal weights. This does not preclude sharper estimates using the integer-valued nature of the counting function and other structural properties.

Theorems~\ref{thm:comparison} and \ref{thm:continuous} are also complementary. For example, with $d=2$, $\w=(4/5,5/4)$, and $t=7/2$, the continuous upper bound is $323433/128000$, the discrete upper bound is $5/2$, and direct summation gives $23/10$. Keeping $t=7/2$ but taking $\w=(1/2,2)$ gives the continuous bound $243/128<5/2$, which is sharper in this case.

\medskip\noindent\textbf{(2) Finite-threshold extrema of two-dimensional Riesz means.}
Larson~\cite{Larson} studied Riesz means on shifted lattices:
\[
 R_{\sigma,\tau}^{\gamma}(\beta;t)=\sum_{j,k\ge1}
 \left(t-(j+\sigma)\sqrt\beta-\frac{k+\tau}{\sqrt\beta}\right)_+^\gamma,
\]
where $\beta>0$, $\gamma>0$, and $\sigma,\tau>-1$. His Theorem 1.3 shows that if $\sigma,\tau>-1/2$, the stretching parameter maximizing this function tends to $(1+2\tau)/(1+2\sigma)$ as $t\to\infty$.

For $\sigma=\tau=0$ and $\gamma=1$, the case $d=2$ of Theorem~\ref{thm:exact} gives
\[
 \max_{\beta>0}R_{0,0}^{1}(\beta;m+1/2)
 =\frac{m(m-1)(2m-1)}{12},\qquad m\ge2,
\]
with the maximum attained only at $\beta=1$. Larson's Theorem 1.1 also establishes uniqueness of the maximizing heat-trace weights in the two-dimensional unshifted case, whereas our Theorem~\ref{thm:heat} quantifies the loss in arbitrary dimension.

In dimension two, the rates below also follow from inequality (27) in the proof of Larson's Theorem 1.3~\cite{Larson}. Theorem~\ref{thm:continuous} gives a short proof of the corresponding estimate in arbitrary dimension.
\begin{cor}\label{cor:asympweight}
Fix $d\ge2$. For each $t>d$, the maximum of $R_{\w}(t)$ over the normalized weight space is attained. If $\w(t)$ is any maximizing weight vector, then as $t\to+\infty$,
\begin{equation}\label{eq:asympweight}
 \begin{gathered}
 \Delta(\w(t))=O_d(t^{-1}),\qquad
 \sum_{i=1}^d(\log w_i(t))^2=O_d(t^{-1}),\\
 \max_i|w_i(t)-1|=O_d(t^{-1/2}).
 \end{gathered}
\end{equation}
\end{cor}
\begin{proof}
If $t>d$, then $R_{\one}(t)>0$. Whenever $R_{\w}(t)>0$, we have $\sum_iw_i<t$, and thus $t^{-(d-1)}<w_i<t$. Hence the maximum can be sought on the compact set of normalized weights satisfying $t^{-(d-1)}\le w_i\le t$. On this set the Riesz mean is a finite sum with a uniformly bounded index set and is continuous, so a maximizer exists.

Put $m=\lfloor t\rfloor$ and $\theta=t-m$. By Theorem~\ref{thm:exact} and the counting formula in its proof,
\[
 R_{\one}(t)=\binom md\left(\frac{m-d}{d+1}+\theta\right)
 =\frac{(t-d/2)^{d+1}}{(d+1)!}+O_d(t^{d-1}).
\]
This expansion follows from $d!\binom md=m^d-\frac{d(d-1)}2m^{d-1}+O_d(m^{d-2})$, uniformly for $0\le\theta<1$. Put $s=t-d/2$ and $\Delta=\Delta(\w(t))$. By maximality and \eqref{eq:DeltaCont},
\[
 s^{d+1}-(s-\Delta/2)_+^{d+1}\le C_d t^{d-1}
\]
for sufficiently large $t$ and some positive constant $C_d$ depending only on $d$. Thus $\Delta/2<s$. The inequality $s^{d+1}-(s-\Delta/2)^{d+1}\ge(\Delta/2)s^d$ gives $\Delta=O_d(t^{-1})$. Equation \eqref{eq:Delta} implies $w_i(t)\to1$ for every $i$. The quadratic expansion $\Delta=\frac12\sum_i(\log w_i)^2+O(\sum_i|\log w_i|^3)$ following Theorem~\ref{thm:local} yields the remaining two estimates.
\end{proof}

\Needspace{6\baselineskip}
\medskip\noindent\textbf{(3) First-order Riesz means of quantum harmonic oscillators.}
Let $\omega_1,\ldots,\omega_d>0$ be the frequencies. In the normalization used in \cite{LYZ}, the eigenvalues of the quantum harmonic oscillator are
\[
 E_{\boldsymbol{k}}=\sum_{i=1}^d\omega_i(k_i+1/2),\qquad
 \boldsymbol{k}\in\mathbb{Z}_{\ge0}^d.
\]
Let $E_0=\frac12\sum_i\omega_i$ be the ground-state energy and $g=(\prod_i\omega_i)^{1/d}$ the geometric mean of the frequencies. Define its first-order Riesz mean by
\[
 \mathcal R_{\boldsymbol{\omega}}(E)=\sum_{\boldsymbol{k}\in\mathbb{Z}_{\ge0}^d}(E-E_{\boldsymbol{k}})_+.
\]
Setting $x_i=k_i+1$ and $w_i=\omega_i/g$, we obtain
\begin{equation}\label{eq:osc}
 \mathcal R_{\boldsymbol{\omega}}(E)=g R_{\w}\left(\frac{E+E_0}{g}\right).
\end{equation}
By Theorem~\ref{thm:comparison}, for every real $E$,
\begin{equation}\label{eq:oscupper}
 \mathcal R_{\boldsymbol{\omega}}(E)\le
 g\int_{-1/2}^{1/2}R_{\one}\left(\frac{E+E_0}{g}+s\right)\dd s.
\end{equation}
In particular, for each integer $m\ge d$, Theorem~\ref{thm:exact} yields
\begin{equation}\label{eq:oscexact}
 \mathcal R_{\boldsymbol{\omega}}\bigl(g(m+1/2)-E_0\bigr)
 \le g\left[\binom m{d+1}+\frac12\binom md\right].
\end{equation}
Equality holds if and only if $\omega_1=\cdots=\omega_d=g$. Thus, when the product of frequencies is fixed and the shifted energy threshold $E+E_0=g(m+1/2)$ is fixed, the isotropic frequencies give the unique maximum. Since $E_0$ depends on the frequencies, this result does not directly imply an extremum at a fixed unshifted energy threshold $E$.

\medskip\noindent\textbf{(4) Threshold intervals of equal-weight optimality.}
Theorem~\ref{thm:exact} determines the exact extrema at half-integer thresholds, while the counterexample following Theorem~\ref{thm:comparison} shows that equal weights do not maximize the Riesz mean at every threshold. Using the product minimization problem in Section 3, we now characterize the structure of the set of thresholds at which equal weights maximize the Riesz mean.

Write $Q_d(N)=M_d(N)^{1/d}$ for $N\ge1$, set $Q_d(0)=0$, and define the optimal value $F_d(t)=\sup_{\w:\,\prod_iw_i=1}R_{\w}(t)$, with $w_i>0$. For every $t>0$, the following variational identity holds, where $N$ ranges over integers:
\begin{equation}\label{eq:variational}
 F_d(t)=\max_{0\le N\le\lfloor t^d\rfloor}\{Nt-dQ_d(N)\}.
\end{equation}

Indeed, for any normalized weight vector $\w$,
\[
 R_{\w}(t)=\max_A\left\{|A|t-\sum_{i=1}^dw_iS_i\right\},
\]
where $A$ ranges over all finite subsets of $\N^d$, including the empty set (for which each $S_i=0$). This maximum is attained by $A=\{\x\in\N^d:\w\cdot\x<t\}$, and $|A|\le\prod_i\lfloor t/w_i\rfloor\le t^d$. If $A$ is nonempty, the arithmetic--geometric mean inequality gives $\sum_i w_iS_i\ge d(\prod_i S_i)^{1/d}\ge dQ_d(|A|)$. Hence $F_d(t)$ does not exceed the right-hand side of \eqref{eq:variational}.

Conversely, for each positive integer $N$, take a set $A$ attaining $M_d(N)$ and choose weights $w_i=Q_d(N)/S_i$ as in \eqref{eq:duality}. Then $R_{\w}(t)\ge Nt-dQ_d(N)$. The empty set gives the lower bound zero. This proves \eqref{eq:variational} and shows that the supremum defining $F_d(t)$ is attained. The identity converts the continuous weight optimization problem into a discrete problem of minimizing products of coordinate sums.

\Needspace{4\baselineskip}
\begin{thm}\label{thm:interval}
Let $d\ge2$ and $m\ge d$ be integers. Put $N_m=\binom md$, $T_m=\binom{m+1}{d+1}$ and $Q_d(N)=M_d(N)^{1/d}$ for $N\ge1$, with $Q_d(0)=0$. Define
\begin{align}
 \alpha_{d,m}&=\max_{0\le N<N_m}\frac{d(T_m-Q_d(N))}{N_m-N},\label{eq:alpha}\\
 \beta_{d,m}&=\min_{N_m<N\le(m+1)^d}\frac{d(Q_d(N)-T_m)}{N-N_m},\label{eq:beta}
\end{align}
where $N$ ranges over integers. If $m\ge d+1$, then
\[
 m<\alpha_{d,m}<m+\frac12<\beta_{d,m}<m+1.
\]
If $m=d$, then $\alpha_{d,d}=d$ and $d+1/2<\beta_{d,d}<d+1$.

For any $t\in[m,m+1]$, the inequality
\begin{equation}\label{eq:interval}
 R_{\w}(t)\le R_{\one}(t)
\end{equation}
holds for all weights satisfying $w_i>0$ and $\prod_iw_i=1$ if and only if $t\in[\alpha_{d,m},\beta_{d,m}]$. At every interior point of this interval, $\w=\one$ is the unique maximizer. At either endpoint in $(m,m+1)$, there is also a maximizing weight vector distinct from $\one$. When $m=d$ and $t=d$, all normalized weights attain the maximum zero.
\end{thm}
\begin{proof}
By Theorem~\ref{thm:productexact}, $Q_d(N_m)=T_m$. For $m\le t\le m+1$, $R_{\one}(t)=N_mt-dT_m$. In \eqref{eq:variational} the upper bound on the integer $N$ may be enlarged to $(m+1)^d$, because the preceding proof shows that $Nt-dQ_d(N)\le F_d(t)$ for every $N\ge0$. Thus equal weights maximize the Riesz mean if and only if
\[
 (N-N_m)t\le d(Q_d(N)-T_m),\qquad 0\le N\le(m+1)^d.
\]
Rearranging separately for $N<N_m$ and $N>N_m$ gives $t\ge\alpha_{d,m}$ and $t\le\beta_{d,m}$. This also proves that the set of such thresholds in $[m,m+1]$ is a closed interval.

Let $t_0=m+1/2$. By Theorem~\ref{thm:exact}, for every $N\ne N_m$,
\begin{equation}\label{eq:strictline}
 Nt_0-dQ_d(N)<N_mt_0-dT_m.
\end{equation}
For $N=0$ this is clear. If $N>0$ and equality holds, take a set $A$ attaining $M_d(N)$ and construct weights as in \eqref{eq:duality}. Then
\[
 Nt_0-dQ_d(N)\le R_{\w}(t_0)\le R_{\one}(t_0)=N_mt_0-dT_m.
\]
Both inequalities must be equalities, so Theorem~\ref{thm:exact} gives $\w=\one$. Since $t_0$ is not an integer, equality in \eqref{eq:duality} further forces $A=A_m$, contradicting $N\ne N_m$. The strict inequality \eqref{eq:strictline} and the finite index sets in \eqref{eq:alpha} and \eqref{eq:beta} immediately imply $\alpha_{d,m}<t_0<\beta_{d,m}$.

We next show that no integer threshold $q\ge d+1$ is a threshold of equal-weight optimality. Take
\[
 \w_\varepsilon=(e^{-\varepsilon},e^{\varepsilon},1,\ldots,1),\qquad
 \x^*=(q-d+1,1,\ldots,1),\qquad \varepsilon>0.
\]
As $\varepsilon\to0^+$, we have $q-\w_\varepsilon\cdot\x^*=(q-d)\varepsilon+O(\varepsilon^2)$. Retaining the linear contributions of all points in $A_{q-1}$ and the positive-part contribution of $\x^*$, and using the coordinate-sum formula from the proof of Theorem~\ref{thm:productexact}, we obtain
\begin{align*}
 R_{\w_\varepsilon}(q)-R_{\one}(q)
 &\ge-\binom q{d+1}(e^{-\varepsilon}+e^{\varepsilon}-2)
 +(q-\w_\varepsilon\cdot\x^*)_+\\
 &=(q-d)\varepsilon+O(\varepsilon^2)>0
\end{align*}
for sufficiently small $\varepsilon>0$. Thus, when $m\ge d+1$, neither $m$ nor $m+1$ is a threshold of equal-weight optimality, and hence $m<\alpha_{d,m}<t_0<\beta_{d,m}<m+1$. When $m=d$, $N_d=T_d=1$, so \eqref{eq:alpha} gives $\alpha_{d,d}=d$; since $d+1$ is not a threshold of equal-weight optimality, we have $t_0<\beta_{d,d}<d+1$.

Finally, we discuss uniqueness. For any normalized weight vector $\w\ne\one$, the function $R_{\w}(t)-R_{\one}(t)$ is convex on $[m,m+1]$ and strictly negative at $t_0$. If it attained zero at an interior point of the interval of equal-weight optimality, convexity and nonpositivity on that interval would force it to vanish on the entire interval of equal-weight optimality, contradicting its strict negativity at $t_0$.

If $t$ is an endpoint lying in $(m,m+1)$, attainment of the extremum in \eqref{eq:alpha} or \eqref{eq:beta} gives some $N\ne N_m$ with $Nt-dQ_d(N)=R_{\one}(t)$. Take a set attaining $M_d(N)$ and construct weights as in \eqref{eq:duality}; this gives a maximizing weight vector. Here $N>0$ because $R_{\one}(t)>0$. If the weight vector were $\one$, then, since $t$ is not an integer, equality in \eqref{eq:duality} would force $A=A_m$, contradicting $N\ne N_m$. Thus there is a maximizing weight vector distinct from $\one$. When $m=d$ and $t=d$, the inequality $\sum_iw_i\ge d$ shows that all normalized weights give zero.
\end{proof}

By \eqref{eq:alpha} and \eqref{eq:beta}, determining the endpoints $\alpha_{d,m}$ and $\beta_{d,m}$ and their asymptotic behavior as $m\to\infty$ for fixed $d$ is closely related to product minimization at cardinalities other than those of complete simplex lattice sets. Another open problem is to determine the best stability constant in \eqref{eq:global}, or its optimal dependence on $m$ and $d$.

\end{document}